\documentclass[12pt,a4paper]{article}
\usepackage[utf8]{inputenc}
\usepackage[english]{babel}
\usepackage[a4paper,margin=1in]{geometry}
\usepackage{tikz}
\usetikzlibrary{arrows.meta,positioning,fit,calc,backgrounds}
\usepackage{amsmath,amssymb,amsthm,mathtools,bm}
\usepackage{siunitx}
\usepackage{booktabs,tabularx,longtable,multirow,array}
\usepackage{graphicx}
\usepackage{float}
\usepackage{placeins}
\usepackage{adjustbox}
\usepackage{newunicodechar}
\newunicodechar{₂}{$_2$}
\usepackage{natbib}
\usepackage{pdflscape}
\usepackage[ruled,vlined]{algorithm2e}
\usepackage[font=small,labelfont=bf,justification=centering]{caption}
\usepackage{subcaption}
\usepackage[dvipsnames]{xcolor} 
\usepackage{soul}
\sethlcolor{lightgray}
\usepackage{tikz}
\usetikzlibrary{positioning,calc}
\usepackage{pgfplots}
\pgfplotsset{compat=1.18}
\usepackage{pgfplotstable}
\tikzstyle{block} = [draw,rectangle,thick,minimum height=2em,minimum width=2em,fill=green!10!white]

\usepackage{tikz}
\usetikzlibrary{arrows.meta,positioning,fit,calc}
\usepackage{enumitem}
\usepackage{authblk}
\usepackage{pifont} 

\usepackage[normalem]{ulem}
\usepackage{url}
\usepackage{setspace}
\usepackage{hyperref}
\providecommand{\doi}[1]{\href{https://doi.org/#1}{\nolinkurl{https://doi.org/#1}}}
\hypersetup{colorlinks=true,linkcolor=blue,citecolor=blue,urlcolor=blue}
\usepackage{attachfile}

\title{\Large Disruptions in Supply Chains: Definition, Origins, and Assessment Measures\thanks{Chapter 2 of \emph{Supply Chain Resilience and Sustainability: Principles, Models, and Emerging Directions}, Springer.}}
 
\author{Hossein Mirzaee\\
\small University of British Columbia, Vancouver, British Columbia, Canada\\
\small \texttt{hossein.mirzaee@ubc.ca} $\mid$ \texttt{hosseinmirzaee93@gmail.com}}

\date{\vspace{-1.5cm}}

\begin{document}

\maketitle

\begin{abstract}
\noindent
Supply chain disruptions have evolved from an occasional phenomenon to an inherent feature of international business operations; however, research on this topic is marked by a lack of conceptual clarity. This chapter develops a unified perspective of supply chain disruptions, which is organized around four perspectives. First, it define what a disruption is and discuss why disruption deserves special attention by managers, differentiating this concept from that of supply chain uncertainty. Second, it classifies disruptions by origin, spanning natural disasters, geopolitical and regulatory shocks, technological failures, supplier-side vulnerabilities, and demand-side volatility, using the COVID-19 pandemic, the 2021 Suez Canal blockage, and recent trade tensions as recurring illustrations. Third, it analyzes disruption consequences, differentiating the vertical depth of impact at a disrupted node from the horizontal propagation of impact across the network---the ripple effect. Fourth, and as its central contribution, the chapter critically reviews the metrics used to assess supply chain resilience against disruptions, presenting formal operations research formulations of time-to-recovery, performance loss, and resilience indices, and addressing whether disruption measurement and resilience assessment constitute analytically distinct exercises. The chapter closes by identifying implications for how performance benchmarks and recovery targets should be defined in practice.
\end{abstract}
 
\vspace{2mm}
 
\section{Introduction}
\label{sec:introduction}
 
For most of the modern history of operations management, disruptions occupied a peripheral position in supply chain thinking. Supply chains were designed for efficiency---lean inventories, single sourcing, global outsourcing---under an implicit assumption that the operating environment would remain broadly stable. Disruptive events were treated as exceptional contingencies, addressed through insurance or ad hoc crisis response rather than through systematic design. The past two decades have dismantled that assumption. A sequence of severe, globally visible disruptions has demonstrated that supply chain shocks are neither rare nor isolated, and that the very design choices that maximize efficiency under stable conditions can amplify damage when conditions break down \citep{chopra2004managing, sheffi2005supply}.
 
The COVID-19 pandemic provided the best example to date. Within weeks of its appearance, the supply side, demand side, transportation infrastructure and workforce shocks spread through nearly all sectors of the economy, exposing decades-old fragilities in the structure of international business \citep{ivanov2020predicting}. Yet the pandemic must be understood not as an anomaly but rather the worst case within a pattern. In 2011, the T\=ohoku earthquake and tsunami caused months-long production disruptions in automotive and electronics worldwide. In 2021, the blocking of the Suez Canal by the Ever Given caused twelve percent of global trade to come to a halt for six days with consequences that rippled way beyond. Escalation of trade friction and tariff policies have been forcing firms to realign sourcing networks under pressure of time. Natural disasters driven by climate change are becoming more frequent and intense. While these disruptions vary in causes, they have one feature in common: a sudden disturbance of material, informational, or financial flow followed by lingering consequences.

In response to the observed pattern, academic research has produced an extensive body of research on supply chain disruptions and resilience \citep{tang2006perspectives, hosseini2019review}. However, the speed with which this body of knowledge has formed resulted in fragmentation that has been inhibiting both further scholarship and practical application. Various definitions of “disruption,” including conflation with another concept of uncertainty, abound in literature. Disruptions origins classification schemes rarely agree across studies. Most importantly, a connection between disruptions measurement and resilience assessment is often implicit, resulting in hard-to-compare metrics that are difficult to operationalize in practice.

This chapter seeks to fill these gaps. Its goal is to develop a solid theoretical framework for research of supply chain disruptions upon which subsequent chapters in this volume on resilience strategies will be built. This chapter strives to achieve four goals. First, it defines the notion of a supply chain disruption and shows why the concept needs a separate managerial attention (Section \ref{sec:definition}). Second, it draws a clear distinction between disruption and uncertainty, concepts that are confused in literature and lead to inappropriate risk management practices (Section \ref{sec:uncertainty}). Third, it classifies disruptions based on their origins and analyzes the consequences thereof, paying special attention to the ripple effect as the mechanism of spreading localized shock into a network-wide disruption (Sections \ref{sec:origins} and \ref{sec:consequences}). Finally, and in accordance with the main emphasis of the chapter, it reviews the metrics for measuring supply chain resilience against disruptions, offering formal OR formulations for the key metrics and discussing whether the tasks of measuring disruptions and assessing supply chain resilience are analytically different (Section \ref{sec:metrics}). Section \ref{sec:conclusion} concludes the chapter and ties it to further analysis of resilience strategies in the rest of the volume.

In what follows, this chapter takes a sector-agnostic perspective. Concepts and metrics introduced here apply to supply chains in general, and some examples are provided to illustrate the discussion without being restricted to a particular industry.
 
\section{Supply Chain Disruptions: Definition and Significance}
\label{sec:definition}
 
\subsection{Defining supply chain disruption}
\label{subsec:defining}
 
The analysis of supply chain disruptions requires a careful definition of what a disruption actually is. The question is more complex than one may think at first glance: the literature provides numerous definitions that differ in scope and analytical relevance, and the lack of consistent definitions has long been a barrier to cumulative research on the topic \citep{katsaliaki2022supply}.

One of the most prominent initial definitions has been provided by \citet{craighead2007severity}, who described supply chain disruptions as unforeseen incidents that interrupt the normal flow of materials and goods in a supply chain, making firms within the chain subject to both operational and financial risks. \citet{kleindorfer2005managing} approached the notion from the viewpoint of risk management and distinguished between disruption risks (arising from natural disasters, terrorism, political instability, and so on) and the regular risks of matching supply and demand. \citet{wagner2008empirical} stressed the negative deviation from expected performance as an important characteristic of a disruption.

This chapter adopts the following definition:
 
\begin{quote}
\emph{A supply chain disruption is a discrete and identifiable event that arises either internally or externally and disrupts the normal material, informational, and financial flows of a supply chain, thus leading to a negative deviation from the planned performance of the chain.}
\end{quote}
 
Three aspects of the definition deserve to be noted. Firstly, a disruption is always \emph{discrete and identifiable}: it begins at some point in time, continues for a certain period of time and ends, which allows one to speak about the recovery time. Secondly, a disruption \emph{materially interrupts flows}: slight perturbations which can be easily overcome using existing slack in operations cannot be treated as disruptions. Finally, a disruption is \emph{consequence-driven} rather than cause-driven: an event is considered a disruption by its effect, not by the cause behind it.
 
\subsection{Why disruptions warrant dedicated managerial attention}
\label{subsec:significance}
 
The idea of disruption management as an important aspect of general managerial activity, rather than a temporary problem, can be justified by the scale and the persistence of losses caused by disruptions.

One of the pieces of direct evidence relates to the financial performance of firms. According to \citet{hendricks2005empirical} who studied over 800 disruptions announced by public companies, there were abnormal stock price movements of about $-40\%$ with respect to the benchmarks for a period of three years around the time of announcements of disruptions, together with increased equity risk. Importantly, the study found that the negative effect was persistent, it lasted at least for two years after the disruptions. Therefore, disruptions are not temporary problems but inflict a lasting harm to the value of the firm.

In addition to loss of shareholders' value, disruption implications relate to multiple aspects of business performance:
 
\begin{itemize}
    \item \textbf{Inventory and service levels.} Disruptions affect the inbound flow of materials and lead to depletion of inventories, which results in stockouts and lower service levels that were developed for many years. In addition, failure of service level during the disruption causes customers to switch to the competing firms, part of whose demand will not come back.
    \item \textbf{Revenue stream continuity.} Disruption directly leads to lost sales, whereas increased costs due to expediting, emergency sourcing, and overtime compensation occur when the revenues are low.
    \item \textbf{Supplier and buyer relationships.} The disruptions create additional strain on contractual relations. Force majeure clauses, allocation disputes, and emergency negotiations can convert long-lasting collaborative relations into adversarial.
    \item \textbf{Market position.} As disruption does not affect all competing companies equally, market shares shift among them. Fast recovery from the disruption can result in capturing of the market share by the recovering firms – hence, explaining the strategic importance of resilience in this regard \citep{sheffi2005supply}.
\end{itemize}
 
Two structural trends exacerbate the situation. First, globalization causes elongation and thinning of the supply chain, making firms more vulnerable to events occurring far away. Second, widespread implementation of lean principles removes any buffers of inventories that could absorb these disturbances \citep{chopra2004managing}. The result is a supply chain landscape in which disruptions are simultaneously more likely to occur and more damaging when they do. Understanding what disruptions are, where they originate, and how their impacts should be measured is therefore the necessary starting point for any serious resilience effort, and it is to the first of these conceptual clarifications, the distinction between disruption and uncertainty, that the next section turns.
 
\section{Disruptions and Uncertainty: A Necessary Distinction}
\label{sec:uncertainty}
 
Few conceptual confusions have caused as much practical mischief in supply chain risk management as the conflation of \emph{disruption} with \emph{uncertainty}. The two terms are frequently used interchangeably in both academic and managerial discourse, yet they denote fundamentally different phenomena, and the risk management responses appropriate to each are correspondingly different. This section draws the distinction precisely, because the assessment measures developed later in this chapter (Section~\ref{sec:metrics}) are meaningful only when it is clear what is being measured.
 
\subsection{Supply chain uncertainty}
\label{subsec:sc_uncertainty}
 
Uncertainty is an \emph{epistemic condition}: it refers to incomplete or imperfect knowledge about the current or future state of the supply chain and its environment \citep{vandervorst2002identifying}. A demand forecast that may err by ten percent in either direction, a supplier lead time that fluctuates from week to week, an exchange rate whose future value is unknown---these are manifestations of uncertainty. Uncertainty is continuous and ever-present. It does not ``occur'' at a point in time; it is a standing feature of the decision environment within which every supply chain operates.
 
In the language of operations research, uncertainty is typically represented through the probability distributions (or uncertainty sets, when distributions are unavailable) attached to model parameters: stochastic demand $\tilde{d}$, random yield $\tilde{\rho}$, uncertain lead time $\tilde{L}$. Managing uncertainty is the province of safety stock, safety lead time, forecast improvement, and hedging---mechanisms that buffer routine variability around expected values \citep{zsidisin2003grounded}.
 
\subsection{How disruptions differ}
\label{subsec:how_differ}
 
A disruption, by contrast, is an \emph{event}: discrete, identifiable, and materially consequential, as defined in Section~\ref{sec:definition}. Where uncertainty describes a lack of knowledge about states, a disruption is a realized interruption of flows. The distinction can be summarized along four dimensions:
 
\begin{enumerate}
    \item \textbf{Ontological status.} Uncertainty is a property of the decision-maker's information; a disruption is a property of the world. Uncertainty exists even when nothing goes wrong; a disruption is something going wrong.
    \item \textbf{Temporal structure.} Uncertainty is continuous and persistent; a disruption has an onset, a duration, and (usually) a recovery, which is precisely what makes time-based resilience metrics well-defined.
    \item \textbf{Magnitude and frequency.} Uncertainty generates frequent, small deviations around expected performance; disruptions are comparatively rare events that produce large, structural deviations \citep{kleindorfer2005managing}.
    \item \textbf{Appropriate response.} Uncertainty is managed through buffering and pooling mechanisms sized to routine variability; disruptions demand dedicated resilience strategies---redundancy, flexibility, contingency planning, and recovery capabilities---of the kind examined in Chapter~3 of this volume.
\end{enumerate}

\begin{figure}[htbp]
\centering
\begin{tikzpicture}[scale=0.85]
  \begin{scope}
    \draw[->] (0,0) -- (5.4,0) node[below] {$t$};
    \draw[->] (0,0) -- (0,3.4) node[left] {$P(t)$};
    \draw[dashed] (0,2.2) -- (5.2,2.2);
    \node[left] at (0,2.2) {$P_0$};
    \draw[very thick]
      (0,2.2) -- (0.3,2.35) -- (0.6,2.05) -- (0.9,2.3) -- (1.2,2.15)
      -- (1.5,2.4) -- (1.8,2.1) -- (2.1,2.25) -- (2.4,2.0) -- (2.7,2.3)
      -- (3.0,2.15) -- (3.3,2.35) -- (3.6,2.05) -- (3.9,2.25)
      -- (4.2,2.1) -- (4.5,2.3) -- (4.8,2.2) -- (5.1,2.28);
    \node[align=center] at (2.6,-0.85)
      {\small (a) Uncertainty: continuous,\\ \small small deviations};
  \end{scope}
  \begin{scope}[xshift=7.2cm]
    \draw[->] (0,0) -- (5.4,0) node[below] {$t$};
    \draw[->] (0,0) -- (0,3.4) node[left] {$P(t)$};
    \draw[dashed] (0,2.2) -- (5.2,2.2);
    \node[left] at (0,2.2) {$P_0$};
    \draw[very thick]
      (0,2.2) -- (1.4,2.2)                 
      -- (1.8,0.7)                          
      -- (2.7,0.7)                          
      .. controls (3.6,1.0) and (4.1,1.9) .. (4.6,2.2)  
      -- (5.1,2.2);
    \draw[dotted] (1.4,0) -- (1.4,2.2);
    \node[below] at (1.4,0) {\scriptsize $t_d$};
    \draw[dotted] (4.6,0) -- (4.6,2.2);
    \node[below] at (4.6,0) {\scriptsize $t_r$};
    \node[align=center] at (2.6,-0.85)
      {\small (b) Disruption: discrete,\\ \small large departure and recovery};
  \end{scope}
\end{tikzpicture}
\caption{The performance signatures of uncertainty and disruption. (a) Uncertainty manifests as continuous, small-amplitude fluctuation of performance around its nominal level $P_0$, absorbed by routine buffers. (b) A disruption is a discrete event: performance departs sharply from nominal at onset $t_d$ and is restored through dedicated recovery actions at $t_r$.}
\label{fig:uncertainty_vs_disruption}
\end{figure}
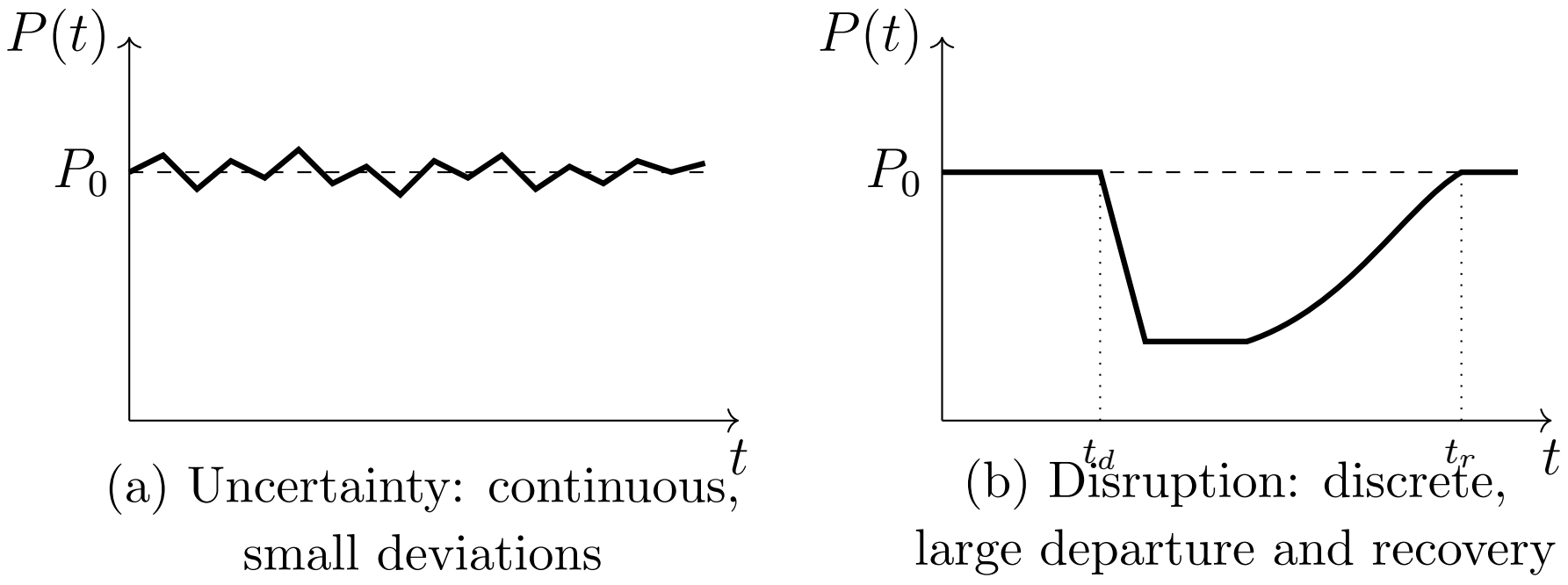
 
Figure~\ref{fig:uncertainty_vs_disruption} visualizes the contrast: uncertainty produces continuous, small-amplitude fluctuation around nominal performance, whereas a disruption produces a discrete, large-amplitude departure followed by recovery. The two concepts are related, of course. The \emph{occurrence} of a disruption is itself uncertain ex ante, which is why disruption risk can be embedded in stochastic and robust optimization models through scenario sets or uncertainty budgets \citep{mirzaee2024comparing}. But the relationship is one of nesting, not identity: disruption risk is a particular, heavy-tailed species of uncertainty, and treating it with the tools designed for routine variability is precisely the error the distinction guards against.
 
\subsection{The cost of conflation}
\label{subsec:conflation}
 
Why is the distinction important in practice? Combining the two results in systematically mismatched approaches to risk management. An organization that views disruption risk as business as usual absorbs it through higher safety stocks, which are sized to handle ordinary demand variability and get depleted within days in the event of failure of an important supplier or closure of a transportation corridor. Conversely, an organization that sees each case of routine variability as a “disruption” ends up building expensive contingency measures whose cost does not pay for themselves in light of relatively small variations being managed. The history of the COVID-19 pandemic offers numerous cases of the latter mistake: lean organizations with safety stocks sized for the forecast error were insufficient in the face of an outlier many magnitudes greater than the forecast error \citep{ivanov2020predicting}. Good risk assessment and good strategy start from good recognition of the issue at hand.
 
\section{Origins and Classification of Supply Chain Disruptions}
\label{sec:origins}
 
\begin{figure}[H]
\centering
\begin{tikzpicture}[
  font=\small,
  root/.style={draw, rounded corners=3pt, thick, fill=gray!15,
               minimum width=4.6cm, minimum height=0.95cm, align=center},
  cat/.style={draw, rounded corners=2pt, thick, fill=white,
              minimum width=2.35cm, minimum height=0.8cm, align=center},
  ex/.style={align=center, text width=2.35cm, font=\scriptsize}
]
  \node[root] (root) at (0,0) {\textbf{Supply chain disruption origins}};
 
  \node[cat] (nat)  at (-5.6,-1.9) {Natural\\disasters};
  \node[cat] (geo)  at (-2.8,-1.9) {Geopolitical \&\\regulatory};
  \node[cat] (tech) at (0,-1.9)    {Technological\\failures};
  \node[cat] (sup)  at (2.8,-1.9)  {Supplier-side\\vulnerabilities};
  \node[cat] (dem)  at (5.6,-1.9)  {Demand-side\\disruptions};
 
  \draw[thick] (root.south) -- ++(0,-0.35) -| (nat.north);
  \draw[thick] (root.south) -- ++(0,-0.35) -| (geo.north);
  \draw[thick] (root.south) -- (tech.north);
  \draw[thick] (root.south) -- ++(0,-0.35) -| (sup.north);
  \draw[thick] (root.south) -- ++(0,-0.35) -| (dem.north);
 
  \node[ex] at (-5.6,-3.15) {earthquakes\\pandemics\\extreme weather};
  \node[ex] at (-2.8,-3.15) {tariffs, sanctions\\export controls\\border closures};
  \node[ex] at (0,-3.15)    {cyberattacks\\IT outages\\data breaches};
  \node[ex] at (2.8,-3.15)  {bankruptcies\\quality failures\\single sourcing};
  \node[ex] at (5.6,-3.15)  {demand collapse\\demand surges\\panic buying};
 
  \draw[thick] (-6.9,-3.85) -- (1.3,-3.85);
  \node[font=\scriptsize\itshape] at (-2.8,-4.15) {predominantly exogenous};
  \draw[thick] (1.5,-3.85) -- (6.9,-3.85);
  \node[font=\scriptsize\itshape] at (4.2,-4.15) {partly endogenous to design};
\end{tikzpicture}
\caption{A taxonomy of supply chain disruption origins with representative examples. The left-hand categories are predominantly exogenous to the supply chain, whereas supplier-side and demand-side origins are partly endogenous---shaped by the network design and sourcing choices of the focal firm.}
\label{fig:origins_taxonomy}
\end{figure}
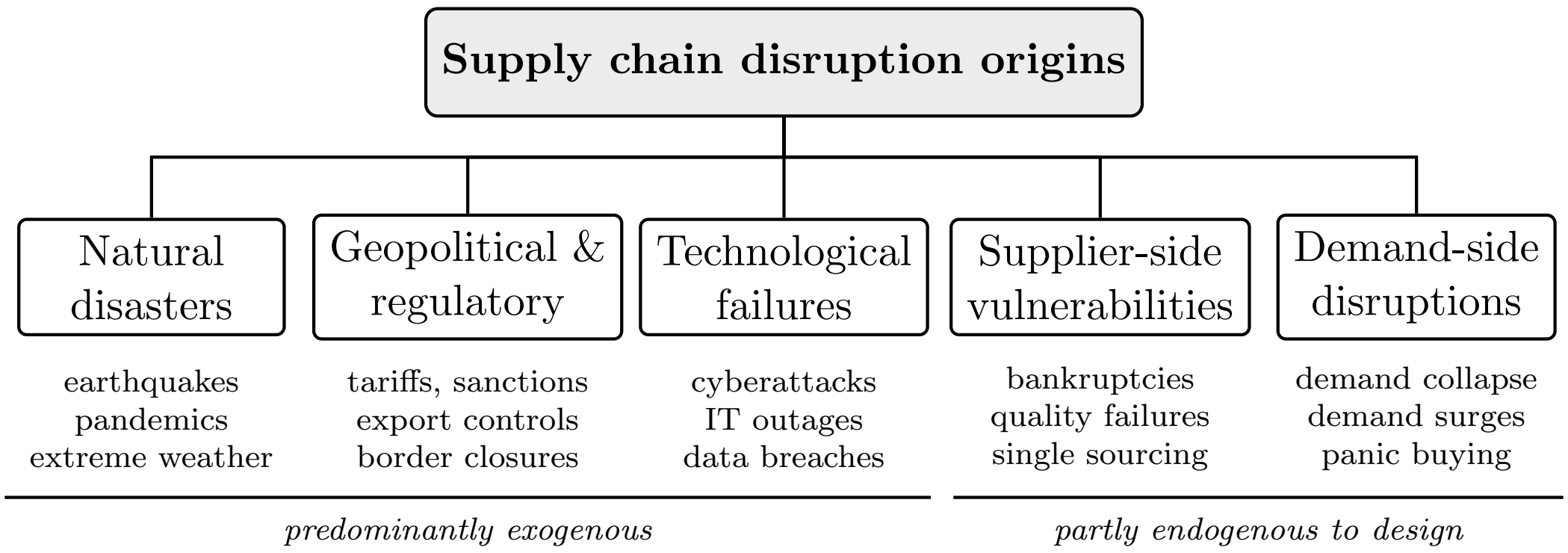

The definition used in Section \ref{sec:definition} being causally neutral, a specific classification based on origins needs to be developed in order to make the concept operational. There are two advantages of classifying disruptions according to their origins. From an analytical perspective, such a classification helps structure the literature and allows for comparisons across studies. From a practical perspective, it is the starting point of any disruption risk analysis, as origins lead to different probabilities of occurrence, different time horizons of anticipation, different geographical impacts, and different mitigation possibilities \citep{chopra2004managing, tang2006perspectives}. This section introduces five main origins, and then gives three cases illustrating these categories. Figure~\ref{fig:origins_taxonomy} summarizes the classification.

\subsection{Natural disasters}
\label{subsec:natural}
 
Disruptions caused by natural disasters such as earthquakes, tsunamis, hurricanes, floods, forest fires, and pandemics constitute the most obvious class of disruptive events. They have certain features of exogeneity: disruption sources lie completely beyond the supply chain, and the concentration in geography combined with broad networking. An example of such disruptions is the 2011 Tōhoku earthquake where only the physical damage occurred in one part of Japan, while the concentration of automotive and semiconductor suppliers in this area led to spreading disruption in assembly plants all around the world \citep{katsaliaki2022supply}. The phenomenon of climate change is expected to increase the frequency and magnitude of weather disruptions among the class discussed, with the direct effect on the scale of investments required to build resilience.
 
\subsection{Geopolitical and regulatory disruptions}
\label{subsec:geopolitical}
 
Wars, sanctions, increases in tariffs, export restrictions, border closings, and sudden changes in regulation form a second type of disruption whose sources are human and organizational in nature. Unlike natural disasters that occur without much warning, geopolitical events usually build up with time passing through increased tensions and failed negotiations; however, their longevity tends to be much longer, and their geographic dimension depends on politics rather than geography. Recent tariff disputes represent a good example: firms face not only an interruption but a lasting new cost environment, and the empirical record shows that tariff escalations trigger costly reallocations of sourcing networks rather than temporary workarounds \citep{fajgelbaum2024, moradlou2021}.
 
\subsection{Technological failures}
\label{subsec:technological}
 
Supply chains that become digitalized are increasingly prone to vulnerabilities associated with technology disruption. The types of technology disruption include cyberattacks, IT infrastructure disruptions, data breach, and disruptions in the communication network infrastructure that is critical for collaboration and coordination of the processes. There are two key features that set technology disruptions apart from other disruptions. First, they happen instantaneously and concurrently across locations because of the speed of dissemination of the disruption; hence, they exhibit different spatiality than disruptions caused by localized natural phenomena. Secondly, disruptions in technology can be of adversarial origin and as such the probability of disruptions depends on the measures taken to protect oneself against it. The case of 2017 NotPetya is illustrative of a global logistics disruption caused by digital disruption \citep{katsaliaki2022supply}.
 
\subsection{Supplier-side vulnerabilities}
\label{subsec:supplier}
 
A fourth category originates within the supply base itself: supplier bankruptcies, quality failures, capacity shortfalls, labor strikes, and single-source dependencies. These disruptions are endogenous to supply chain design choices---a network that concentrates volume with one supplier in one region has, in effect, manufactured its own exposure. The literature on supplier selection has therefore increasingly integrated resilience criteria alongside cost and quality, recognizing that the selection decision is simultaneously a risk-exposure decision \citep{mirzaee2024sustainability, mirzaee2023robust}. Supplier-side origins deserve particular attention because they are the category over which the focal firm has the greatest design control.
 
\subsection{Demand-side disruptions}
\label{subsec:demand}
 
Disruptions can also originate downstream. Sudden demand collapses (as experienced by aviation and hospitality in early 2020), demand surges (as experienced simultaneously by producers of medical supplies), and panic-buying dynamics all interrupt planned flows as surely as supply failures do---in these cases by invalidating the demand assumptions on which production and distribution plans rest. Demand-side disruptions interact perniciously with behavioral amplification: order inflation and hoarding responses propagate distorted signals upstream, the bullwhip effect operating under crisis conditions \citep{mirzaee2024comparing}.
 
\subsection{Three illustrative events}
\label{subsec:illustrations}
 
Three recent events, referenced throughout this chapter, illustrate how the categories combine in practice. The \textbf{COVID-19 pandemic} is best understood as a compound disruption: a natural-origin event that simultaneously produced supply-side interruptions (factory closures), demand-side shocks in both directions, logistics capacity collapse, and---through policy responses---geopolitical restrictions on the movement of goods and people \citep{ivanov2020predicting}. The \textbf{2021 Suez Canal blockage} was, by contrast, a pure logistics infrastructure disruption: a single-point failure in a physical bottleneck through which approximately twelve percent of global trade flows, demonstrating how network topology concentrates risk. The \textbf{ongoing trade tensions} among major economies exemplify the geopolitical category in its long-duration form: less an interruption than a lasting deformation of the trade environment, requiring structural rather than operational responses.
 
Two lessons emerge from the classification exercise. First, origin categories are not mutually exclusive in practice; severe real-world disruptions are frequently compound. Second, and more consequentially for what follows: while origins differ enormously, their \emph{consequences} exhibit strong structural regularities---performance drops, propagates, and recovers in patterns that are remarkably consistent across origin categories. It is this regularity that makes a unified treatment of consequences (Section~\ref{sec:consequences}) and a common family of assessment metrics (Section~\ref{sec:metrics}) possible at all.
 
\section{Consequences of Supply Chain Disruptions and the Ripple Effect}
\label{sec:consequences}
 
Having established what disruptions are and where they originate, the chapter now turns to what they do. Understanding the anatomy of disruption consequences is not merely descriptive; it determines what the assessment metrics of Section~\ref{sec:metrics} must capture. The central argument of this section is that disruption consequences possess two orthogonal dimensions---a \emph{vertical} dimension describing how severe the impact is at a given node, and a \emph{horizontal} dimension describing how far the impact spreads across the network---and that the widely discussed ripple effect belongs to the second dimension: it is a propagation mechanism, not a category of consequence.
 
\subsection{Direct consequences: the vertical dimension}
\label{subsec:direct}
 
The most immediate consequences of a disruption manifest at the disrupted node itself. A flooded factory ceases production; a bankrupt supplier stops shipping; a blocked canal holds vessels in place. These direct consequences can be characterized along three attributes that jointly define what may be called the \emph{vertical depth} of a disruption:
 
\begin{itemize}
    \item \textbf{Severity}: the magnitude of the performance loss at the affected node---the fraction of capacity, throughput, or service level lost while the disruption is active.
    \item \textbf{Duration}: the length of time the node remains in its degraded state, from disruption onset until the initiating cause is resolved.
    \item \textbf{Recovery profile}: the trajectory along which performance returns to its nominal level once restoration begins---abrupt, linear, or gradual, depending on the nature of the damage and the recovery resources deployed.
\end{itemize}
 
Vertical depth is a node-level property. Two disruptions of identical severity and duration at the same node are equivalent in vertical terms regardless of what happens elsewhere in the network. It is precisely this locality that makes vertical consequences the natural input to node-level assessment metrics such as time-to-recovery, formalized in Section~\ref{sec:metrics}.
 
\subsection{Indirect consequences across the network}
\label{subsec:indirect}
 
Supply chains, however, are networks, and the defining feature of a network is that nodes do not fail in isolation. When an upstream facility stops shipping, its customers are deprived of inputs; when their inventories are exhausted, they too stop producing, depriving \emph{their} customers in turn. The consequences experienced by these downstream partners---production stoppages, missed deliveries, lost sales at firms that suffered no direct damage whatsoever---are the indirect consequences of the original event. The empirical significance of indirect consequences is difficult to overstate: in most severe disruptions, the aggregate losses incurred by indirectly affected firms exceed the losses at the directly disrupted node by a wide margin \citep{hendricks2005empirical, katsaliaki2022supply}.
 
\subsection{The ripple effect as a propagation mechanism}
\label{subsec:ripple}
 
The mechanism by which localized consequences become network-wide is known in the literature as the \emph{ripple effect} \citep{ivanov2014ripple, dolgui2018ripple}. The ripple effect describes the downstream propagation of disruption impacts through the supply network: the disruption ``ripples'' outward from its epicenter, structurally degrading the performance of successive tiers, in a manner analogous to the waves spreading from a stone dropped into water.
 
Two conceptual clarifications are essential. First, the ripple effect must be distinguished from the better-known \emph{bullwhip effect}. The bullwhip effect is the amplification of \emph{demand-signal variability} as orders travel upstream---a high-frequency, information-driven phenomenon that operates continuously under normal conditions. The ripple effect, by contrast, is the propagation of \emph{structural disruption} downstream: it is a low-frequency, event-driven phenomenon triggered by the failure of network elements \citep{dolgui2018ripple, dolgui2021ripple}. The two can interact---a disruption may simultaneously trigger ripple propagation downstream and panic-ordering amplification upstream, as observed during the COVID-19 pandemic \citep{mirzaee2024comparing}---but they are distinct mechanisms requiring distinct controls.
 
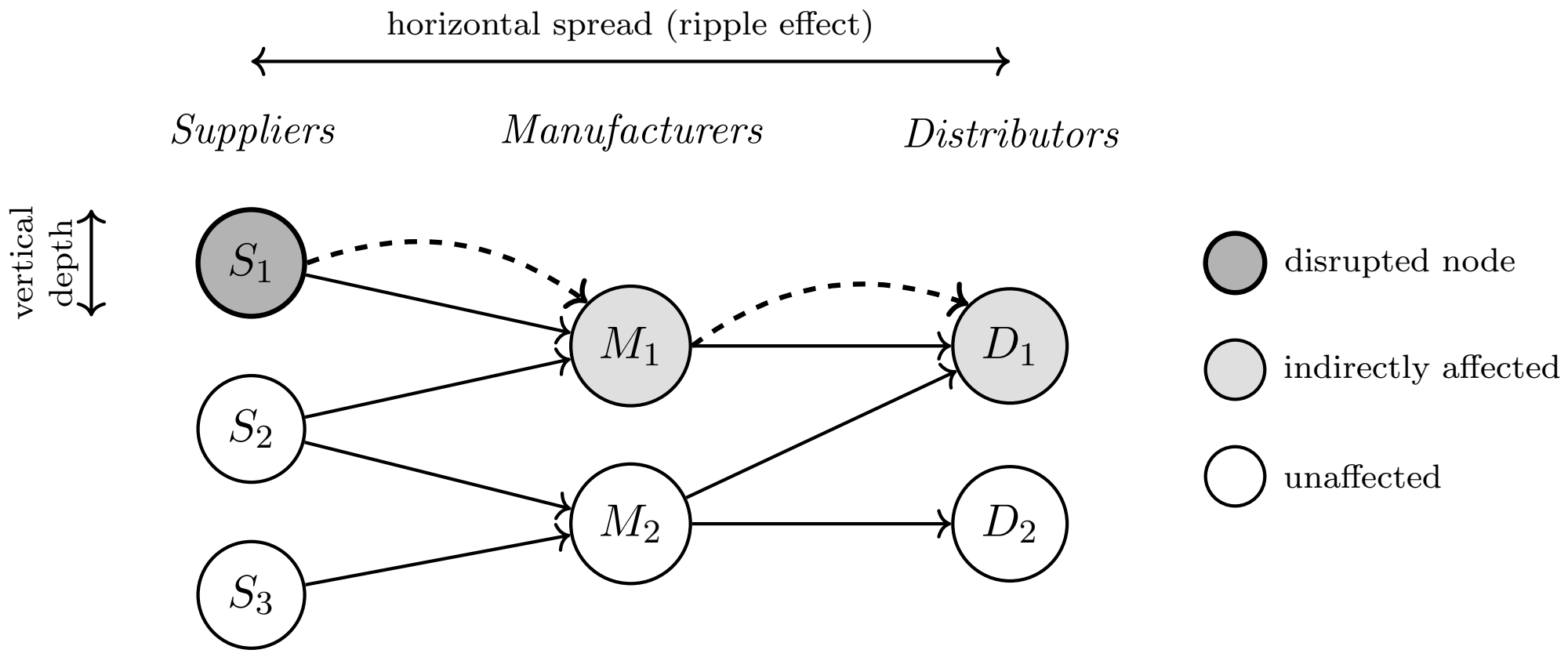
\begin{figure}[htbp]
\centering
\begin{tikzpicture}[
  font=\small,
  node distance=1.1cm,
  plant/.style={draw, thick, circle, minimum size=0.85cm, fill=white},
  hit/.style={draw, very thick, circle, minimum size=0.85cm, fill=gray!60},
  aff/.style={draw, thick, circle, minimum size=0.85cm, fill=gray!25},
  flow/.style={->, thick},
  ripple/.style={->, very thick, dashed}
]
  \node[font=\footnotesize\itshape] at (0,2.1)  {Suppliers};
  \node[font=\footnotesize\itshape] at (3.2,2.1) {Manufacturers};
  \node[font=\footnotesize\itshape] at (6.4,2.1) {Distributors};
 
  \node[hit]   (s1) at (0,1)    {$S_1$};
  \node[plant] (s2) at (0,-0.4) {$S_2$};
  \node[plant] (s3) at (0,-1.8) {$S_3$};
 
  \node[aff]   (m1) at (3.2,0.3)  {$M_1$};
  \node[plant] (m2) at (3.2,-1.2) {$M_2$};
 
  \node[aff]   (d1) at (6.4,0.3)  {$D_1$};
  \node[plant] (d2) at (6.4,-1.2) {$D_2$};
 
  \draw[flow] (s1) -- (m1);
  \draw[flow] (s2) -- (m1);
  \draw[flow] (s2) -- (m2);
  \draw[flow] (s3) -- (m2);
  \draw[flow] (m1) -- (d1);
  \draw[flow] (m2) -- (d2);
  \draw[flow] (m2) -- (d1);
 
  \draw[ripple] (s1.east) to[bend left=28] (m1.north west);
  \draw[ripple] (m1.east) to[bend left=28] (d1.north west);
 
  \draw[<->, thick] (-1.35,0.55) -- (-1.35,1.45);
  \node[rotate=90, font=\scriptsize, align=center] at (-1.75,1.0)
    {vertical\\depth};
 
  \draw[<->, thick] (0,2.7) -- (6.4,2.7);
  \node[font=\scriptsize] at (3.2,3.0) {horizontal spread (ripple effect)};
 
  \node[hit, minimum size=0.5cm, label=right:{\scriptsize disrupted node}]
    at (8.3,1.0) {};
  \node[aff, minimum size=0.5cm, label=right:{\scriptsize indirectly affected}]
    at (8.3,0.1) {};
  \node[plant, minimum size=0.5cm, label=right:{\scriptsize unaffected}]
    at (8.3,-0.8) {};
\end{tikzpicture}
\caption{The two dimensions of disruption consequences on a stylized three-tier network. A disruption at supplier $S_1$ has a vertical depth (severity and duration at the node itself) and a horizontal spread: the loss of $S_1$'s output propagates downstream through $M_1$ to $D_1$ (dashed arrows)---the ripple effect---while paths served by unaffected suppliers continue to operate. Whether vertical depth translates into wide horizontal spread depends on network topology and substitutability, not on the depth itself.}
\label{fig:ripple_dimensions}
\end{figure}

Second, and central to the taxonomy of this section: the ripple effect is not a \emph{type} of consequence alongside severity or duration. It is the \emph{transmission channel} through which node-level consequences generate network-level consequences. In the two-dimensional language introduced above, vertical depth describes the consequence at a point; the ripple effect governs the horizontal spread of consequences across the network. A disruption of great vertical depth at a peripheral, easily substitutable node may produce negligible ripple; a moderate disruption at a structurally critical hub---a single-source supplier of a non-substitutable component, a logistics chokepoint such as the Suez Canal---may propagate through the entire network. Vertical depth and horizontal spread are therefore genuinely orthogonal, and network topology, substitutability, and inventory positioning determine how the former translates into the latter \citep{ivanov2018revealing, hosseini2019review}. Figure~\ref{fig:ripple_dimensions} illustrates the two dimensions on a stylized three-tier network.

\subsection{Why the distinction matters for assessment}
\label{subsec:why_matters}
 
The two-dimensional framework for anatomy, which was proposed in the preceding section, has a straightforward methodological implication. Evaluation metrics that focus exclusively on vertical depth (e.g., recovery times and performance losses per node and facility, respectively) will always underestimate the effects of disruptions in terms of their structural importance due to the lack of consideration of propagation. At the same time, network-level metrics that focus exclusively on the structure of the network could fail to point out the exact location of structural importance on the causal path. For an evaluation framework to be comprehensive, it is important to take both types of metrics into account, and this need provides the structure for the following discussion of the measures of resilience: node-level metrics based on performance on one hand, and network-level structural metrics on the other.
 
\section{Assessing Supply Chain Resilience Against Disruptions}
\label{sec:metrics}
 
The preceding sections established what disruptions are, where they come from, and how their consequences unfold. This section addresses the question at the chapter's center: how should the resilience of a supply chain against disruptions be assessed? The question is consequential because assessment is the hinge between concept and action. Without quantifiable measures, resilience remains an aspiration---invoked in strategy documents but absent from the objective functions, constraints, and performance dashboards through which supply chains are actually managed. This section reviews the principal families of assessment measures, presents their formal structure from an operations research perspective, and closes by examining whether disruption measurement and resilience assessment are analytically distinct exercises.
 
\subsection{What assessment means}
\label{subsec:assessment_meaning}
 
Before metrics can be reviewed, the object of measurement must be fixed. Supply chain resilience is commonly defined, following \citet{ponomarov2009understanding}, as the adaptive capability of the supply chain to prepare for unexpected events, respond to disruptions, and recover from them by maintaining continuity of operations at the desired level of connectedness and control. Complementary definitions emphasize the ability to return to the original state or to move to a new, more desirable one after being disturbed \citep{christopher2004building}, and the capacity to do so in a timely and cost-effective manner \citep{tukamuhabwa2015supply}.
 
Two features of these definitions matter for measurement. First, resilience is inherently \emph{temporal}: it concerns behavior over the disruption--recovery cycle, not performance at a point in time. Second, resilience is \emph{relative to a baseline}: it is defined by deviation from, and return to, some reference performance level. Any faithful metric must therefore track a performance trajectory against a baseline over time. This observation motivates the canonical analytical device of the field: the disruption profile.
 
\begin{figure}[htbp]
\centering
\begin{tikzpicture}[scale=1.0]
  \draw[->] (0,0) -- (10.2,0) node[below] {$t$};
  \draw[->] (0,0) -- (0,4.2) node[left] {$P(t)$};
  \draw[dashed] (0,3.5) -- (10,3.5);
  \node[left] at (0,3.5) {$P_0$};
  \fill[gray!25]
    (2.5,3.5) -- (3.3,1.2) -- (4.8,1.2)
    .. controls (6.5,1.6) and (7.5,3.1) .. (8.6,3.5) -- cycle;
  \draw[very thick] (0,3.5) -- (2.5,3.5);            
  \draw[very thick] (2.5,3.5) -- (3.3,1.2);          
  \draw[very thick] (3.3,1.2) -- (4.8,1.2);          
  \draw[very thick] (4.8,1.2) .. controls (6.5,1.6) and (7.5,3.1) .. (8.6,3.5); 
  \draw[very thick] (8.6,3.5) -- (10,3.5);           
  \draw[dotted] (2.5,0) -- (2.5,3.5);
  \node[below] at (2.5,0) {$t_d$};
  \draw[dotted] (3.3,0) -- (3.3,1.2);
  \node[below] at (3.3,0) {$t_m$};
  \draw[dotted] (8.6,0) -- (8.6,3.5);
  \node[below] at (8.6,0) {$t_r$};
  \draw[dashed] (0,1.2) -- (4.8,1.2);
  \node[left] at (0,1.2) {$P_{\min}$};
  \node at (4.8,2.5) {\small performance loss area};
\end{tikzpicture}
\caption{The disruption profile (``resilience triangle''). A disruption at $t_d$ degrades performance from its nominal level $P_0$ to $P_{\min}$, reached at $t_m$; recovery restores nominal performance at $t_r$. The shaded region between $P_0$ and $P(t)$ over $[t_d,t_r]$ is the performance loss area of Eq.~(\ref{eq:pla}).}
\label{fig:disruption_profile}
\end{figure}
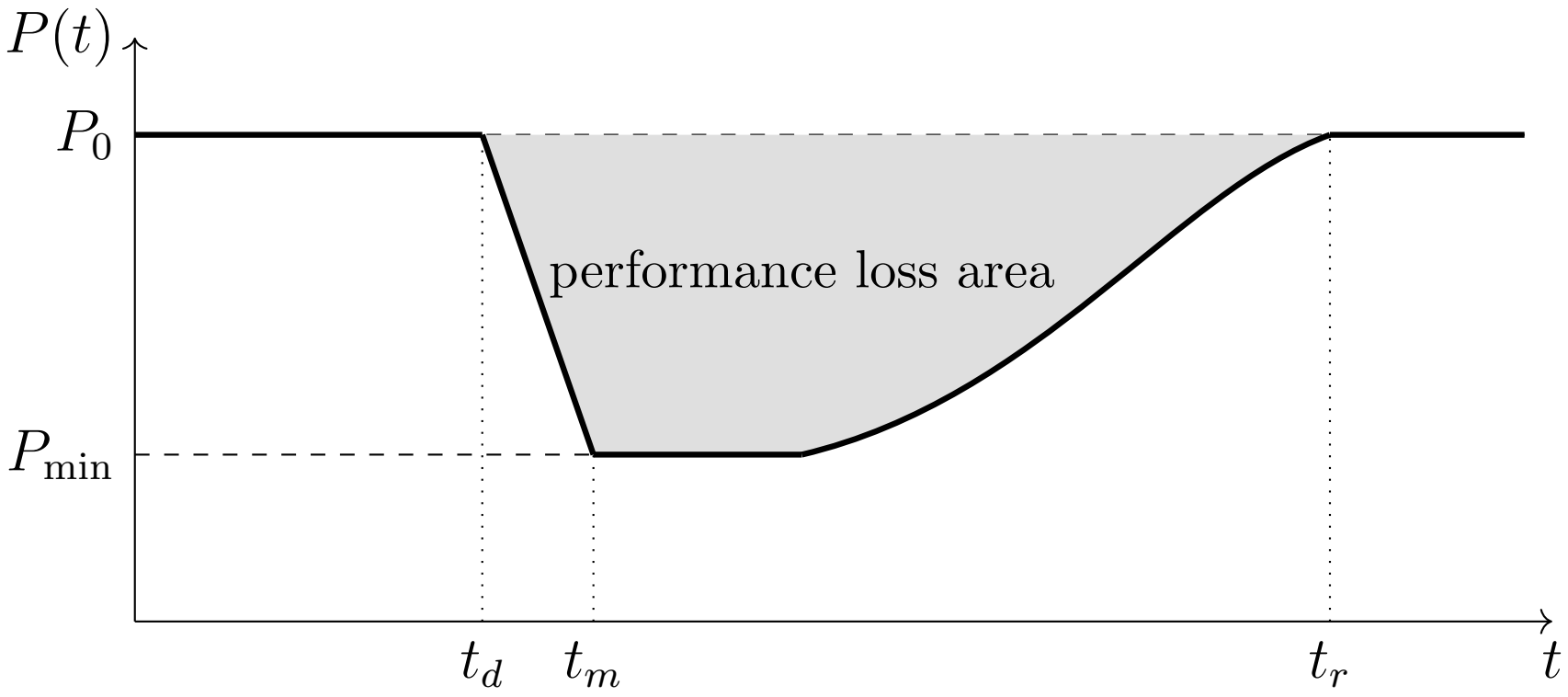

Let $P(t)$ denote a scalar performance indicator of the supply chain at time $t$---throughput, fill rate, service level, or output, depending on context---and let $P_0$ denote its nominal (pre-disruption) level. A disruption occurring at time $t_d$ drives performance down to a degraded level; recovery actions initiated thereafter restore performance until, at time $t_r$, the nominal level (or a new steady state) is reattained. The resulting trajectory, depicted in Fig.~\ref{fig:disruption_profile}, is often called the \emph{resilience triangle} \citep{hosseini2019review}. Virtually every quantitative resilience metric in the literature is a functional of this trajectory.
 
\subsection{Performance-based disruption metrics}
\label{subsec:performance_metrics}
 
The first family of measures quantifies the vertical dimension identified in Section~\ref{sec:consequences}: how badly, and for how long, performance is degraded. Three metrics dominate the literature.
 
\paragraph{Time-to-recovery.} The most widely used measure, both academically and industrially, is the time-to-recovery (TTR):
\begin{equation}
\mathrm{TTR} = t_r - t_d,
\label{eq:ttr}
\end{equation}
the elapsed time between disruption onset and the restoration of nominal performance. TTR is intuitive, easily communicated, and directly comparable across facilities and events; industrial risk-mapping programs routinely elicit TTR estimates for every node of the supply network. Its principal limitation is equally evident from Fig.~\ref{fig:disruption_profile}: TTR is silent about \emph{depth}. A shallow, slow recovery and a catastrophic, fast one may exhibit identical TTR while imposing vastly different losses.
 
\paragraph{Maximum performance loss.} The complementary depth measure is
\begin{equation}
\Delta P_{\max} = P_0 - P_{\min},
\label{eq:maxloss}
\end{equation}
often normalized as $\Delta P_{\max}/P_0$ to yield the maximum fractional degradation. It captures severity at its worst moment but is, symmetrically, silent about duration.
 
\paragraph{Performance loss area.} The measure that integrates both depth and duration is the area between the nominal and actual performance trajectories over the disruption--recovery window:
\begin{equation}
\mathrm{PLA} = \int_{t_d}^{t_r} \bigl[P_0 - P(t)\bigr]\,\mathrm{d}t.
\label{eq:pla}
\end{equation}
The PLA---the area of the resilience triangle---is the single most informative scalar summary of a disruption's operational impact, and it converts naturally into monetary terms when $P(t)$ is measured in units of contribution-generating output. Its normalized complement provides what is perhaps the most common quantitative resilience index in the literature:
\begin{equation}
R = \frac{\displaystyle\int_{t_d}^{t_r} P(t)\,\mathrm{d}t}{\displaystyle\int_{t_d}^{t_r} P_0\,\mathrm{d}t}
  \;=\; 1 - \frac{\mathrm{PLA}}{P_0\,(t_r - t_d)},
\qquad R \in [0,1],
\label{eq:resilience_index}
\end{equation}
where $R = 1$ corresponds to a supply chain whose performance never departs from nominal (perfect resilience with respect to the event) and smaller values indicate proportionally larger cumulative losses \citep{hosseini2019review}. Equation~(\ref{eq:resilience_index}) makes precise the intuition that resilience is about \emph{maintaining performance through} a disruption, not merely surviving it.
 
\paragraph{Disruption cost.} Finally, all of the above admit monetary translation. The total disruption cost aggregates lost contribution margin over the loss area, recovery expenditures (expediting, emergency sourcing, overtime), contractual penalties, and---hardest to estimate but frequently largest---the long-run cost of lost customers and market share \citep{hendricks2005empirical}. Cost-based measures are indispensable for investment justification: the economic case for any resilience strategy rests on comparing its cost against the expected disruption cost it averts.
 
\subsection{Capability- and structure-based resilience metrics}
\label{subsec:capability_metrics}
 
Performance-based metrics share a limitation: they are \emph{ex post}, computable only after (or conditional on) a disruption realization. A second family of measures assesses resilience \emph{ex ante}, by quantifying the capabilities and structural properties that determine how the network would respond to hypothetical disruptions. Recent work has begun consolidating such indicators into practitioner-facing dashboards spanning preparedness, recovery, network, and process dimensions \citep{ivanov2025resilient}.
 
\paragraph{Redundancy indicators.} Redundancy measures quantify the slack deliberately held in the system: safety stock coverage (days of demand protected), backup supplier availability (fraction of spend dual-sourced), and reserve capacity margins. Redundancy is the most direct---and most expensive---resilience lever, and its indicators are correspondingly the easiest to audit \citep{sheffi2005supply}.
 
\paragraph{Flexibility indicators.} Flexibility measures capture the ability to \emph{reconfigure} rather than to absorb: the number of qualified alternative suppliers per critical component, production line changeover ranges, logistics rerouting options, and product substitutability. \citet{kamalahmadi2016developing} operationalize supplier-level resilience through composite flexibility and reliability scores incorporated directly into supplier selection, illustrating how capability metrics migrate into decision models.
 
\paragraph{Structural (network) indicators.} A third group evaluates the topology of the network itself, connecting directly to the horizontal dimension of Section~\ref{sec:consequences}. Node criticality indices measure the network-wide performance loss attributable to the failure of a single node; density, connectivity, and path-redundancy measures characterize the availability of alternative flow routes; and exposure indices quantify the fraction of total flow traversing identified bottlenecks. Structural indicators are the natural instruments for anticipating ripple-effect propagation, since they identify precisely the hubs and chokepoints at which moderate vertical shocks translate into severe horizontal spread \citep{hosseini2019review, ivanov2018revealing}.
 
\subsection{Embedding resilience assessment in optimization models}
\label{subsec:or_models}
 
For the operations researcher, metrics are ultimately of interest insofar as they can be embedded in decision models---so that resilience is not merely measured but \emph{optimized}. The dominant vehicle for this embedding is scenario-based stochastic programming \citep{hosseini2019review}.
 
Consider a supply chain design problem in which first-stage decisions $\mathbf{x} \in \mathcal{X}$ (network configuration, supplier selection, capacity, pre-positioned inventory, and the adoption of resilience strategies) must be fixed before disruptions are observed, and second-stage recourse decisions $\mathbf{y}(\omega)$ (rerouting, emergency sourcing, backup activation, expediting) are taken after a disruption scenario $\omega \in \Omega$ is realized with probability $p_\omega$. The canonical two-stage formulation is
\begin{align}
\min_{\mathbf{x} \in \mathcal{X}} \quad
& c^{\top}\mathbf{x} \;+\; \sum_{\omega \in \Omega} p_{\omega}\, Q(\mathbf{x}, \omega)
\label{eq:twostage}\\[2pt]
\text{where} \quad
Q(\mathbf{x}, \omega) \;=\; \min_{\mathbf{y}(\omega) \ge 0} \quad
& q_{\omega}^{\top}\mathbf{y}(\omega)
\label{eq:recourse}\\
\text{s.t.} \quad
& W_{\omega}\,\mathbf{y}(\omega) \;\ge\; h_{\omega} - T_{\omega}\,\mathbf{x},
\nonumber
\end{align}
in which the recourse cost $Q(\mathbf{x},\omega)$ internalizes exactly the performance-based measures of Section~\ref{subsec:performance_metrics}: lost sales valued over the disruption window (the monetized loss area), recovery expenditures, and penalty terms. The expected recourse cost $\sum_\omega p_\omega Q(\mathbf{x},\omega)$ is then nothing other than the expected disruption cost associated with design $\mathbf{x}$, so that minimizing (\ref{eq:twostage}) trades off the up-front cost of resilience investments against the disruption losses they avert. In this way the assessment metrics of this section become the objective function through which resilience strategies---the subject of Chapter~3---are evaluated and compared. \citet{mirzaee2024comparing} employ precisely this architecture to compare six resilience strategies for a multistage green supply chain under ripple- and bullwhip-type disruptions, with scenario-dependent recourse capturing both the operational losses and the CO$_2$ emission consequences of each strategy; the formulation illustrates how sustainability objectives, the companion theme of this volume, enter the same assessment framework through additional terms in the recourse function.
 
Alternative uncertainty treatments substitute for the probabilistic machinery when scenario probabilities cannot be credibly estimated. Robust optimization protects feasibility against worst-case realizations within an uncertainty set, with the budget-of-uncertainty approach permitting the analyst to tune conservatism \citep{mirzaee2023robust}; simulation-based assessment evaluates $P(t)$ trajectories under rich operational detail that optimization models cannot tractably carry \citep{ivanov2018revealing}; and Bayesian-network approaches propagate disruption probabilities through the network structure to yield node-level exposure and resilience estimates \citep{hosseini2019review}. These families are complements rather than substitutes: a mature assessment practice uses structural indicators to locate vulnerabilities, simulation to understand dynamic behavior, and optimization to select among candidate resilience investments.
 
\subsection{Are disruption metrics and resilience metrics distinct?}
\label{subsec:distinct}
 
The chapter closes its analytical development with a question that the literature usually leaves implicit: is measuring a \emph{disruption} the same exercise as assessing \emph{resilience}? The answer defended here is that the two are related but analytically distinct, and that the distinction has practical consequences.
 
Disruption metrics---severity, duration, TTR realized in a particular event, PLA of a particular episode---are properties of an \emph{event as experienced by a system}. They are inherently ex post and event-specific. Resilience metrics, by contrast, are properties of the \emph{system itself}: its capabilities, structure, and expected performance over the distribution of disruptions it may face. The resilience index of Eq.~(\ref{eq:resilience_index}) evaluated for one historical event is a disruption measurement; the expectation of that index over a representative scenario set $\Omega$---or its worst case over an uncertainty set---is a resilience assessment.
 
Formally, if $R(\mathbf{x},\omega)$ denotes the realized resilience index of design $\mathbf{x}$ under scenario $\omega$, then disruption measurement reports $R(\mathbf{x},\hat{\omega})$ for a realized $\hat{\omega}$, whereas resilience assessment characterizes the profile of $R(\mathbf{x},\cdot)$ over $\Omega$---through its expectation, its tail (e.g., conditional value-at-risk), or its minimum. The nesting is therefore asymmetric: resilience metrics subsume disruption metrics as their scenario-wise ingredients, but no single disruption measurement, however detailed, constitutes a resilience assessment. A supply chain that recovered quickly from the last event has demonstrated resilience \emph{to that event}; whether it is resilient \emph{simpliciter} depends on how it would fare across the spectrum of events it has not yet faced.
 
The practical consequence concerns benchmarking. Recovery targets set from a single salient disruption---``we must be able to recover from the next event as fast as we recovered from COVID-19''---anchor on one draw from $\Omega$ and systematically misjudge exposures whose signature differs from the anchoring event. Sound practice defines resilience benchmarks over a deliberately constructed scenario portfolio spanning the origin categories of Section~\ref{sec:origins}, weights them by considered likelihood judgments, and revisits the portfolio as the risk landscape evolves. Assessment, in short, must be as forward-looking as the disruptions are unpredictable.
 
\section{Conclusion}
\label{sec:conclusion}
 
This chapter set out to provide the conceptual and analytical foundation on which the study of supply chain resilience rests: a clear definition of what constitutes a disruption, its source, the trajectory of its impact, but most importantly, the measurement of the resilience of a supply chain to these disruptions.
 
The four contributions of this chapter can be summarized as follows. First, the chapter provides a definition of supply chain disruption as an identifiable occurrence which disrupts the flow of materials, information, or financial resources in such a way as to cause a deviation from planned performance, and it justifies those aspects of the definition which have analytical significance such as discreteness, materiality, and consequence anchoring. The existing body of evidence, most notably the losses in value that firms suffer from disruptions, provides a sound reason for considering disruptions as a significant issue to managers rather than just operational noise. Second, the distinction between disruptions and uncertainty is clearly made; while the former is a realized occurrence with a discernible onset, duration, and resolution, the latter is a constant feature of the decision-making environment. Confusing these two concepts results in systematic mismatching of solutions. Third, disruption origins were classified into natural, geopolitical, technological, supplier-side, and demand-side categories, with the important observation that severe real-world events are frequently compound, and that consequences exhibit structural regularities across origins, which is what makes a unified family of assessment measures possible. Fourth, and centrally, the chapter organized disruption consequences along two orthogonal dimensions, vertical depth at the affected node and horizontal spread across the network, with the ripple effect identified as the propagation mechanism linking them, and reviewed the corresponding families of assessment measures: performance-based metrics functional on the disruption profile, capability- and structure-based indicators computable ex ante, and their embedding in stochastic and robust optimization models through which resilience is not merely measured but optimized. The formal analysis of Section~\ref{sec:metrics} yielded a further conceptual dividend: disruption measurement and resilience assessment are analytically distinct exercises, related by an asymmetric nesting in which scenario-wise disruption measurements are ingredients of, but never substitutes for, a resilience assessment defined over the spectrum of events a supply chain may face.
 
For practitioners, the operative lesson is that resilience assessment must be forward-looking, portfolio-based, and embedded in the decision models through which design and investment choices are actually made. For researchers, the open agenda includes the standardization of resilience metrics to permit cross-study comparison, the integration of structural and performance-based measures into unified indices, and the tighter coupling of resilience assessment with sustainability objectives, a coupling this volume takes as its organizing theme.
 
The natural next question is prescriptive: given that resilience can be defined and measured, by what strategies is it \emph{built}? That question, spanning proactive, reactive, and predictive strategies, their strengths, limitations, and combination into coherent portfolios, is the subject of the next chapter.

\bibliographystyle{spbasic}
\bibliography{references}

\end{document}